\documentclass{article}
\usepackage[letterpaper,textwidth=16cm,textheight=22.7cm,centering,footskip=1.1cm]{geometry}
\usepackage[british]{babel}
\usepackage{amsmath,amssymb,amsthm,mathtools}
\usepackage[T1]{fontenc}
\usepackage{lmodern,microtype}
\usepackage{enumitem}
\usepackage{tikz}
\usetikzlibrary{arrows.meta,decorations.markings}
\usepackage[hidelinks]{hyperref}
\newtheorem{theorem}{Theorem}[section]
\newtheorem{lemma}[theorem]{Lemma}
\newtheorem{proposition}[theorem]{Proposition}
\newtheorem{corollary}[theorem]{Corollary}
\theoremstyle{definition}
\newtheorem{example}[theorem]{Example}
\newtheorem{defn}{Definition}[section]
\numberwithin{equation}{section}
\makeatletter
\renewcommand{\tagform@}[1]{\maketag@@@{(\ignorespaces#1\unskip)}}
\makeatother

\newcommand{\setm}{\setminus}
\newcommand{\claim}[1]{\par\medskip\noindent\textit{#1}\par\nobreak\smallskip}

\title{The Structure of 5-Holed Graphs Without 5-Centres}
\author{\large Rong Wu\thanks{Email: \href{mailto:wurong@shmtu.edu.cn}{wurong@shmtu.edu.cn}}\\[0.55em]
    \normalsize School of Sciences\\
    \normalsize Shanghai Maritime University, Shanghai 201306, China}
\date{\today}
\makeatletter
\renewcommand{\@maketitle}{%
  \newpage
  \begin{center}%
    {\LARGE\@title\par}%
    \vskip 0.7em
    {\normalsize\lineskip .5em\begin{tabular}[t]{c}\@author\end{tabular}\par}%
    \vskip 0.72em
    {\normalsize\@date\par}%
  \end{center}%
  \par
}
\makeatother
\begin{document}
\raggedbottom
\allowdisplaybreaks[1]
\maketitle
\begin{abstract}
A graph is \emph{$\ell$-holed} if every induced cycle of length at least four has length $\ell$. Cook, Horsfield, Preissmann, Robin, Seymour, Sintiari, Trotignon and Vu\v{s}kovi\'c characterized $\ell$-holed graphs for $\ell\geq7$. A graph is centre-free if no vertex is complete to a 5-hole. We prove that if a connected graph $G$ contains a hole and has no clique cutset or universal vertex, then $G$ is a centre-free 5-holed graph if and only if it is a blow-up of a 5-cycle or a coherent blow-up of a 5-framework. We also give a recursive characterization of all 5-holed graphs.
\end{abstract}
\vspace{-0.4em}

\section{Introduction}

All graphs considered in this paper are finite and simple, and undirected unless otherwise specified. Let $A,B\subseteq V(G)$ be disjoint. We say that $A$ is \emph{complete} (\emph{anticomplete}) to $B$ if $vw\in E(G)$ ($vw\notin E(G)$) for every $v\in A$ and $w\in B$. A vertex $v\in V(G)\setminus X$ is \emph{mixed} on $X\subseteq V(G)$ if it has both a neighbour and a nonneighbour in $X$. For $v\in V(G)$, let $N_G(v)$ and $N_G[v]=N_G(v)\cup\{v\}$ denote the open and closed neighbourhoods of $v$, respectively. Let $H$ be an induced subgraph of $G$ and $X\subseteq V(G)$. We denote by $N_H(X)$ the set of vertices in $V(H)\setminus X$ with a neighbour in $X$, and write $N_H(v)$ for $N_H(\{v\})$. We write $N_H(C)$ for $N_H(V(C))$ when $C$ is a subgraph of $G$. A vertex is complete (anticomplete) to a set if its singleton set is complete (anticomplete) to that set. For a subgraph $H$ of $G$ and a set $X\subseteq V(G)$, we write $H-X$ for $H[V(H)\setminus X]$. Whenever no ambiguity arises, we write $v\in H$ for $v\in V(H)$ and $X\subseteq H$ for $X\subseteq V(H)$. A stable set is a set of pairwise nonadjacent vertices. For a graph $K$, $\overline K$ denotes its complement. We call $K$ $H$-free if it has no induced subgraph isomorphic to $H$. Let $P_n$ and $C_n$ denote the path and the cycle on $n$ vertices, respectively (with $n\geq3$ for $C_n$). The length of a path $P$ is $|E(P)|$; its internal vertices are the vertices other than its two ends.

Let $G$ be a connected graph and $X\subseteq V(G)$. We say that $X$ is a \emph{cutset} of $G$ if $G-X$ is disconnected. A cutset $X$ is a \emph{clique cutset} if $G[X]$ is a clique, and a \emph{star cutset} if some vertex of $X$ is adjacent to every other vertex of $X$. Such a vertex is called a centre of the star cutset. A vertex is \emph{universal} if it is adjacent to every other vertex.

A \emph{hole} in a graph is an induced cycle of length at least four, and a hole of length $k$ is called a $k$-hole. A hole is odd (even) if its length is odd (even). A graph with no hole is chordal. The girth of a graph containing a cycle is the length of a shortest cycle. Let $\chi(G)$ and $\omega(G)$ denote the chromatic number and the clique number of a graph $G$, respectively. Erd\H{o}s~\cite{erdos} proved that there are graphs with arbitrarily large girth and arbitrarily large chromatic number.

A graph $G$ is perfect if $\chi(H)=\omega(H)$ for every induced subgraph $H$ of $G$. The Strong Perfect Graph Theorem of Chudnovsky, Robertson, Seymour and Thomas~\cite{spgt} asserts that a graph is perfect if and only if neither it nor its complement contains an odd hole. Scott and Seymour~\cite{scottseymour} proved that $\chi(G)\leq 2^{2^{\omega(G)+2}}$ for every odd-hole-free graph $G$, settling a conjecture of Gy\'arf\'as. Chudnovsky and Seymour~\cite{bisimplicial} showed that every nonempty even-hole-free graph has a vertex whose neighbourhood is the union of two cliques. It follows that $\chi(G)\leq2\omega(G)-1$ for every nonempty even-hole-free graph $G$.

A cap is obtained from a hole by adding a vertex adjacent to exactly two consecutive vertices of the hole. Cameron, da Silva, Huang and Vu\v{s}kovi\'c~\cite{cameron} gave a structural description of (cap, even hole)-free graphs and proved that $\chi(G)\leq\lfloor3\omega(G)/2\rfloor$ for such graphs. Wu and Xu~\cite{wuxu} improved the bound to $\lceil4\omega(G)/3\rceil$. More recently, Ran Chen, B. Xu and Y. Xu~\cite{chenxuxu} obtained the bound $\lceil5\omega(G)/4\rceil$, answering a question of Cameron et al.~\cite{cameron}.

For an integer $\ell\geq4$, a graph is \emph{$\ell$-holed} if all its holes have length $\ell$. D. Wu, B. Xu and Y. Xu~\cite{diwu} conjectured that for every integer $q\geq2$, every graph of girth $2q+1$ with no odd hole of length greater than $2q+1$ is 3-colourable. For $q=2$, this is a conjecture of Plummer and Zha~\cite{plummerzha}, proved by Chudnovsky and Seymour~\cite{girthfive}. D. Wu, B. Xu and Y. Xu~\cite{diwu} proved the case $q=3$, Wang and Wu~\cite{wangwu9} proved the case $q=4$, and Rong Chen~\cite{rongchen} proved the cases $q\geq5$. In particular, every triangle-free 5-holed graph is 3-colourable: if it contains a hole, it has girth five, and otherwise it is a forest.

Woodroofe~\cite{woodroofe} proved that the independence complex of every 5-holed graph is vertex decomposable, and hence is shellable and sequentially Cohen--Macaulay. Cook, Horsfield, Preissmann, Robin, Seymour, Sintiari, Trotignon and Vu\v{s}kovi\'c~\cite{cook} characterized $\ell$-holed graphs for $\ell\geq7$. When $\ell\geq7$ is odd, every connected $\ell$-holed graph containing a hole and having no clique cutset or universal vertex is a blow-up of an $\ell$-cycle or of an odd $\ell$-framework. Wang and Wu~\cite{wangwuoptimal} obtained the sharp bound $\chi(G)\leq\omega(G)+\lceil(\omega(G)-1)/(\ell-1)\rceil$ for odd $\ell$-holed graphs with $\ell\geq7$.

The bound of Wang and Wu relies on this structural description. This motivates the study of the structure of 5-holed graphs, a case not covered by that description. The paths joining the two sides of an odd $\ell$-framework have length $(\ell-3)/2$, and hence have length one when $\ell=5$. We describe the structures used here in Sections~\ref{sec:prelim} and~\ref{sec:framework}.

A vertex complete to a 5-hole is called a \emph{5-centre}, and a graph with no 5-centre is called \emph{centre-free}. We prove the following.

\begin{theorem}\label{thm:main}
Let $G$ be a connected graph containing a hole, with no clique cutset or universal vertex. Then $G$ is a centre-free 5-holed graph if and only if it is a blow-up of a 5-cycle or a coherent blow-up of a 5-framework.
\end{theorem}

Blow-ups of a 5-cycle and coherent blow-ups are defined in Definitions~\ref{def:cycle} and~\ref{def:coherent}, respectively. The restriction that $G$ has no 5-centre cannot be omitted, as Example~\ref{ex:obstruction} shows. Under the stronger assumption that $G$ has no star cutset, we obtain the following consequence.

\begin{corollary}\label{cor:star}
Let $G$ be a connected graph containing a hole and having no star cutset. Then $G$ is 5-holed if and only if $G$ is a 5-cycle or an apexed 5-frame.
\end{corollary}

A graph is \emph{threshold} if it has no induced subgraph isomorphic to $P_4$, $C_4$ or $2K_2$, where $2K_2$ is the disjoint union of two edges. An apexed 5-frame consists of two complementary threshold graphs, one disconnected and the other 2-connected, joined by a matching between corresponding vertices, together with a vertex complete to the disconnected threshold graph and anticomplete to the other. See Definition~\ref{def:frame}.

In Sections~\ref{sec:attachment}--\ref{sec:border}, we study attachments to apexed 5-frames and their strong blow-ups and reduce the problem to two borders. The basis theorem of Cook et al.~\cite{cook} is then used in Section~\ref{sec:framework} to obtain a 5-framework. We prove Theorem~\ref{thm:main} and Corollary~\ref{cor:star} in Section~\ref{sec:structure}, and give a recursive characterization of all 5-holed graphs in Section~\ref{sec:centres}.

\section{Preliminaries}\label{sec:prelim}
We use the following terminology from~\cite{cook}. An \emph{ordering} of a set $X$ is a sequence listing each element of $X$ exactly once. Let $x_1,\ldots,x_n$ be an ordering of $X\subseteq V(G)$. For $v\in V(G)\setminus X$, we say that $v$ is adjacent to an \emph{initial segment} of this ordering if, for $1\leq i<j\leq n$, $vx_j\in E(G)$ implies $vx_i\in E(G)$. The initial segment may be empty. An \emph{ordered clique} is a clique with a specified ordering; its first vertex is the first term of that ordering. For disjoint subsets $X,Y\subseteq V(G)$, let $G[X,Y]$ denote the bipartite graph on $X\cup Y$ whose edges are the edges of $G$ between $X$ and $Y$. Given orderings of $X$ and $Y$, we say that $G[X,Y]$ obeys these orderings if each vertex in either set is adjacent to an initial segment of the ordering of the other. A family of subsets of a finite set consists of initial segments of a common ordering if and only if it is linearly ordered by inclusion.

\begin{defn}\label{def:cycle}
Following~\cite{cook}, a \emph{blow-up of a 5-cycle} is a graph $G$ whose vertex set is partitioned into nonempty ordered cliques $W_1,\ldots,W_5$, called \emph{bags}, such that $W_i$ and $W_j$ are anticomplete whenever $i,j$ are distinct and $j\not\equiv i\pm1\pmod 5$, and $G[W_i,W_{i+1}]$ obeys the given orderings for $1\leq i\leq5$ (subscripts are taken modulo five).
\end{defn}

Let $W$ be an ordered clique of $G$ such that each vertex in $V(G)\setminus W$ is adjacent to an initial segment of its ordering. Then every hole of $G$ contains at most one vertex of $W$. Indeed, if a hole $C$ contains two vertices $u,v\in W$, with $u$ preceding $v$ in the ordering, then $u,v$ are consecutive on $C$. Let $w$ be the neighbour of $v$ on $C$ different from $u$. Since $w\notin W$ and $wv\in E(G)$, we have $wu\in E(G)$, a contradiction. By~\cite[(2.2)]{cook}, every blow-up of a 5-cycle is 5-holed. We include a proof and show that such graphs are centre-free.
\begin{lemma}\label{lem:cycle}
Every blow-up of a 5-cycle is 5-holed and centre-free.
\end{lemma}
\begin{proof}
By the preceding observation, a hole meets each bag at most once. Since edges between distinct bags occur only between consecutive bags, the bag indices of a hole form a cycle in the 5-cycle. Hence every hole meets all five bags and has length five. No vertex has neighbours in all five bags, so the graph is centre-free.
\end{proof}

A threshold graph has an ordering $v_1,\ldots,v_n$ of its vertices such that, for each $i\in\{1,\ldots,n\}$, $v_i$ is either isolated or universal in the subgraph induced by $\{v_i,\ldots,v_n\}$. Every connected threshold graph has a universal vertex; if it is 2-connected and has at least three vertices, deleting a universal vertex leaves a connected threshold graph, so it has at least two universal vertices.

\begin{defn}\label{def:frame}
An \emph{apexed 5-frame} $F$ has $k\geq3$ bars $a_ib_i$ ($1\leq i\leq k$). The ends of the bars are called \emph{terminals}; for each $i$, the terminals $a_i$ and $b_i$ are called \emph{mates}. The upper terminals $a_1,\ldots,a_k$ and lower terminals $b_1,\ldots,b_k$ induce threshold graphs $A$ and $B$, respectively, called the terminal graphs, and for distinct $i,j$ exactly one of $a_ia_j,b_ib_j$ is an edge. One of $A,B$ is disconnected and the other is 2-connected. If $A$ is disconnected, there is one further vertex $a_0$, called the apex, complete to $A$ and anticomplete to $B$. The sides are $A^+=F[V(A)\cup\{a_0\}]$ and $B^+=B$. We use $b_0$ and exchange the roles of the sides if $B$ is disconnected. The bars are the only edges between the sides. In particular the disconnected terminal graph has at least two isolated vertices, the mates of universal vertices on the other side.
\end{defn}

\begin{lemma}\label{lem:framefacts}
Let $F$ be an apexed 5-frame. Then:
\begin{enumerate}[label=(\arabic*),nosep]
\item every two distinct vertices of $F$ lie on a common 5-hole;
\item every induced path of length two in $F$ is contained in a 5-hole;
\item for every $v\in V(F)$, $F[N_F(v)]$ is $P_4$-free.
\end{enumerate}
\end{lemma}
\begin{proof}
The sides $A^+$ and $B^+$ are connected threshold graphs, since the apex is complete to the disconnected terminal graph. Let $i,j\in\{1,\ldots,k\}$ with $i\ne j$. By symmetry, we may assume that $a_ia_j\in E(F)$ and $b_ib_j\notin E(F)$. Since $B^+$ is a connected threshold graph, $b_i,b_j$ have a common neighbour $b$ in $B^+$. Thus $a_ia_jb_jbb_ia_i$ is a 5-hole containing both bars. In particular, the two vertices of any one bar also lie on a common 5-hole. For pairs involving the apex, assume that $A$ is disconnected. For each $i$, choose $a_j$ in a component of $A$ different from that containing $a_i$. Then $a_0a_ib_ib_ja_ja_0$ is a 5-hole containing $a_0$ and both vertices of the $i$th bar. This proves (1). For (2), by symmetry and reversal of the path, it suffices to consider the following cases. If the path is contained in $A^+$, it has the form $a_iua_j$, with $a_ia_j\notin E(F)$, so $a_iua_jb_jb_ia_i$ is a 5-hole. If the path is $b_ia_ia_j$, then $b_ib_j\notin E(F)$; for a common neighbour $b$ of $b_i,b_j$ in $B^+$, $b_ia_ia_jb_jbb_i$ is a 5-hole. If the path is $b_ia_ia_0$, let $a_j$ belong to a component of $A$ other than that containing $a_i$; then $b_ia_ia_0a_jb_jb_i$ is a 5-hole. For (3), the neighbourhood of a terminal consists of a threshold graph and its isolated mate, while the neighbourhood of the apex is threshold.
\end{proof}

A theta consists of two nonadjacent vertices joined by three internally disjoint paths such that the union of any two of them is a hole; a pyramid consists of a vertex and a triangle joined by three paths, pairwise disjoint except at the common vertex, such that the union of any two paths together with the edge between their ends in the triangle is a hole; and a prism consists of two disjoint triangles joined by three vertex-disjoint paths such that the union of any two paths together with the edges between their ends is a hole.

\begin{lemma}[{\cite[(3.2)]{cook}}]\label{lem:cookcycle}
Let $G$ be a connected 5-holed graph containing a hole. If $G$ has no clique cutset or universal vertex and contains no induced theta, pyramid or prism, then $G$ is a blow-up of a 5-cycle.
\end{lemma}

\begin{defn}\label{def:gate}
We recall the definitions in~\cite[Section 5]{cook}. For $k\geq3$, a \emph{$k$-bar semigate} of $G$ is a tuple $(A,B,P_1,\ldots,P_k)$ of induced subgraphs of $G$ satisfying the following:

\begin{enumerate}[label=(\roman*),nosep]
\item $A$ and $B$ are connected and $V(A)\cap V(B)=\emptyset$;
\item for $1\leq i\leq k$, $P_i$ is a path from $a_i$ to $b_i$ with $V(P_i)\cap V(A)=\{a_i\}$ and $V(P_i)\cap V(B)=\{b_i\}$;
\item the paths are distinct, and $V(P_i)\cap V(P_j)=\{a_i,b_i\}\cap\{a_j,b_j\}$ for $1\leq i<j\leq k$;
\item $G[V(A),V(B)]$ has maximum degree at most one;
\item $A\cup B\cup P_1\cup\cdots\cup P_k$ is an induced subgraph of $G$.
\end{enumerate}
The graphs $A,B$ are its sides and the paths $P_1,\ldots,P_k$ are its bars. A semigate is a \emph{gate} if there is no $k$-bar semigate $(A',B',P'_1,\ldots,P'_k)$ with $A'\subseteq A$, $B'\subseteq B$ and $P_i\subseteq P'_i$ for each $i$, such that at least one side is a proper subgraph. Every $k$-bar semigate can be reduced to a $k$-bar gate in this way.
\end{defn}

\begin{lemma}[{\cite[(5.8)]{cook}}]\label{lem:cookgate}
If a 5-holed graph $G$ contains a $k$-bar gate, where $k\geq3$, then the subgraph induced by the vertices of that gate is an apexed 5-frame with $k$ bars.
\end{lemma}

\section{Attachments to a frame}\label{sec:attachment}
Let $F$ be an apexed 5-frame. We say that $X\subseteq V(F)$ is \emph{crossing} if there exist $a\in X\cap V(A^+)$ and $b\in X\cap V(B^+)$ such that $ab\notin E(F)$. If $X\cap V(A^+)\ne\emptyset$ and $X\cap V(B^+)\ne\emptyset$, then either $X$ is crossing or $X=\{a_i,b_i\}$ for some $1\leq i\leq k$, since the bars form a matching.
\begin{lemma}\label{lem:path}
Let $G$ be a 5-holed graph, $F$ an apexed 5-frame of $G$ with the maximum number of bars, and $C$ a connected induced subgraph of $G-V(F)$. Assume that $A$ is disconnected. Suppose that for every $v\in V(C)$, $N_F(v)$ is a clique or $N_F(v)\subseteq V(A^+)$ or $N_F(v)\subseteq V(B^+)$, and $N_F(v)\ne V(A^+)$. Then $N_F(C)$ is a clique or $N_F(C)\subseteq V(A^+)$ or $N_F(C)\subseteq V(B^+)$.
\end{lemma}
\begin{proof}
Suppose that $N_F(C)$ is crossing. Let $P=s_1\cdots s_n$ be a shortest induced path in $C$ such that $N_F(P)$ is crossing; such a path exists since $C$ is connected. By hypothesis, $n\geq2$. By the choice of $P$, $N_F(P')$ is not crossing for every proper subpath $P'$ of $P$. In the proof we allow the names of the two sides to be exchanged, so the apex may be denoted by $a_0$ or $b_0$.

\claim{Claim 1. For each $s\in\{s_1,s_n\}$, either $N_F(s)\subseteq V(A^+)$ or $N_F(s)\subseteq V(B^+)$.}
Suppose that $N_F(s_1)=\{a_i,b_i\}$, and put $K=N_F(\{s_2,\ldots,s_n\})$. First suppose $K\subseteq V(A^+)$. Then $K\setminus\{a_i\}\ne\emptyset$. If $K\setminus\{a_i\}=\{a_0\}$, let $h=\min\{j:s_ja_0\in E(G)\}$ and let $a_t$ belong to a component of $A$ not containing $a_i$. Then $b_is_1\cdots s_ha_0a_tb_tb_i$ is a hole of length at least six. Thus $K$ contains a terminal $a_j$ with $j\ne i$.

For each such $j$, let $h=\min\{r:s_ra_j\in E(G)\}$ and let $Q$ be a shortest $b_j$--$b_i$ path in $B^+$. The path $b_is_1\cdots s_ha_jb_j$ and $Q$ form a hole, since $\{s_2,\ldots,s_n\}$ is anticomplete to $V(B^+)$ and $N_F(s_1)=\{a_i,b_i\}$. Its length is $h+2+|E(Q)|$, where $|E(Q)|=1$ if $b_ib_j\in E(F)$ and $|E(Q)|=2$ otherwise. Consequently
\begin{equation}\label{eq:path}
a_ia_j\notin E(F)\quad\text{and}\quad s_2a_j\in E(G)\qquad (a_j\in K,\ j\ne i).
\end{equation}
In particular, $N_F(\{s_1,s_2\})$ contains the crossing pair $\{a_j,b_i\}$, so $n=2$ by the minimality of $P$. Suppose first that $K\subseteq V(A)$. If $A$ is 2-connected, let $a_t$ be a universal vertex of $A$; it is distinct from $a_i,a_j$ and not in $K$ by~\eqref{eq:path}. Now $b_is_1s_2a_ja_tb_tb_0b_i$ is a 7-hole. If $A$ is disconnected, $K$ is a clique, since any two nonadjacent vertices $x,y\in K$ would yield the 4-hole $xs_2ya_0x$. There is a terminal $a_t\notin K\cup\{a_i\}$ nonadjacent to both $a_i,a_j$. Indeed, if $A$ has an isolated vertex in $V(A)\setminus(K\cup\{a_i\})$, we take it as $a_t$. Otherwise, since $A$ has at least two isolated vertices and $K$ is a clique, $a_i$ is isolated and $K=\{a_j\}$, where $a_j$ is also isolated. In this case any $a_t\in V(A)\setminus\{a_i,a_j\}$ has the required property. Now $b_is_1s_2a_ja_0a_tb_tb_i$ is a 7-hole. The absence of chords in both cycles follows from~\eqref{eq:path}, the choice of $a_t$, and the matching between the sides.

Now suppose $A$ is disconnected and $a_0\in K$. If $a_t\notin K$ for some $t\ne i$, the path $b_is_1s_2a_0a_tb_t$ together with a shortest $b_t$--$b_i$ path in $B$ forms a hole of length at least six. Hence all terminals different from $a_i$ belong to $K$. As $a_0\in K=N_F(s_2)$, avoiding the 4-hole $a_is_1s_2a_0a_i$ forces $s_2a_i\in E(G)$. Thus $N_F(s_2)=V(A^+)$, a contradiction. This excludes $K\subseteq V(A^+)$, and symmetry excludes $K\subseteq V(B^+)$. The remaining possibility is $K=\{a_j,b_j\}$ with $j\ne i$. By the minimality of $P$, $N_F(s_h)=\emptyset$ for $2\leq h<n$, since either $a_j$ or $b_j$ together with $\{a_i,b_i\}$ would make $N_F(s_1\cdots s_h)$ crossing. Thus $N_F(s_n)=\{a_j,b_j\}$. Let $Q_A$ be a shortest $a_i$--$a_j$ path in $A^+$ and $Q_B$ a shortest $b_i$--$b_j$ path in $B^+$. Then $P$, $Q_A$ and the edges $s_1a_i,s_na_j$ form a hole, as do $P$, $Q_B$ and the edges $s_1b_i,s_nb_j$. Since $\{|E(Q_A)|,|E(Q_B)|\}=\{1,2\}$, these holes have different lengths, a contradiction. By symmetry, Claim 1 also holds for $s_n$.

\claim{Claim 2. After possibly interchanging $A^+$ and $B^+$, $\emptyset\ne N_F(s_1)\subseteq V(A^+)$, $\emptyset\ne N_F(s_n)\subseteq V(B^+)$, and $N_F(s_h)=\emptyset$ for $2\leq h<n$.}
By the choice of $P$, $N_F(s_1),N_F(s_n)\ne\emptyset$. If $N_F(s_1)\cup N_F(s_n)\subseteq V(A^+)$, then $N_F(s_h)\cap V(B^+)\ne\emptyset$ for some $1<h<n$. Both $N_F(s_1\cdots s_h)$ and $N_F(s_h\cdots s_n)$ intersect $V(A^+)$ and $V(B^+)$. By the choice of $P$, neither is crossing. Since they share a vertex in $V(B^+)$, we have $N_F(s_1\cdots s_h)=N_F(s_h\cdots s_n)=\{a_i,b_i\}$ for some $i$. Hence $N_F(P)=\{a_i,b_i\}$, a contradiction. By Claim 1 and symmetry, we may assume that $N_F(s_1)\subseteq V(A^+)$ and $N_F(s_n)\subseteq V(B^+)$. If $N_F(s_h)$ intersects both $V(A^+)$ and $V(B^+)$ for some $1<h<n$, the same argument applied to $s_1\cdots s_h$ and $s_h\cdots s_n$ yields $N_F(P)=\{a_i,b_i\}$ for some $i$, a contradiction.

Suppose that $N_F(s_h)\cap V(A^+)\ne\emptyset$ for some $1<h<n$. By the choice of $P$, $N_F(s_h\cdots s_n)=\{a_i,b_i\}$ for some $i$. We have $N_F(P)\cap V(B^+)=\{b_i\}$, since any other lower neighbour before $s_h$ would make $N_F(s_1\cdots s_h)$ crossing. Hence there exists $u\in (N_F(P)\cap V(A^+))\setminus\{a_i\}$. Since $ub_i\notin E(F)$, the choice of $P$ implies that $N_P(u)=\{s_1\}$ and $N_P(b_i)=\{s_n\}$. Let $p=\max\{r:s_ra_i\in E(G)\}$. Since $a_is_p\cdots s_nb_ia_i$ is a 5-hole, $n=p+2\geq4$. If $u=a_j$ is a terminal, the path $a_js_1\cdots s_nb_i$, a shortest $b_i$--$b_j$ path in $B^+$, and the edge $b_ja_j$ form a hole of length at least seven. If the only choice of $u$ is $a_0$, choose $a_j$ in a different component of $A$ from $a_i$. Then $a_0s_1\cdots s_nb_ib_ja_ja_0$ is a hole of length at least eight. This excludes an internal vertex having a neighbour on the $A$-side; symmetry completes Claim 2.

Let $A^*=G[V(A^+)\cup\{s_1\}]$ and $B^*=G[V(B^+)\cup\{s_n\}]$. By Claims 1 and 2, $(A^*,B^*,a_1b_1,\ldots,a_kb_k,P)$ is a $(k+1)$-bar semigate, where each of the first $k$ bars has length one. In particular, when $n=2$, the new cross-edge $s_1s_n$ is disjoint from all the old bars, so the matching condition still holds. By Definition~\ref{def:gate} and Lemma~\ref{lem:cookgate}, $G$ contains an apexed 5-frame with $k+1$ bars, a contradiction.
\end{proof}

\section{Maximal strong blow-ups}\label{sec:strong}
In an apexed 5-frame $F$, an edge belongs to no triangle if and only if it is a bar or joins the apex to an isolated vertex of the terminal graph on its side. Indeed, the bars form a matching, the apex is complete to the disconnected terminal graph, and the other terminal graph has at least two universal vertices and at least three vertices.

For a graph $K$, we denote its minimum degree by $\delta(K)$. \begin{defn}\label{def:strong}
A \emph{strong blow-up} $H$ of an apexed 5-frame $F$ has a partition into nonempty cliques $W_s$ ($s\in V(F)$), called bags, satisfying the following conditions. We call $s$ the label of $W_s$. A bag $W_s$ is a \emph{terminal bag} if $s$ is a terminal of $F$.
\begin{enumerate}[label=(\roman*),nosep]
\item for distinct $s,t\in V(F)$ with $st\notin E(F)$, $W_s$ is anticomplete to $W_t$;
\item for every $st\in E(F)$, $\delta(H[W_s,W_t])\geq1$;
\item for every edge $st\in E(F)$ that belongs to a triangle of $F$, $W_s$ is complete to $W_t$.
\end{enumerate}
\end{defn}

For a family of bags $(W_s:s\in I)$ and $U\subseteq I$, put $W(U)=\bigcup_{s\in U}W_s$.
\begin{lemma}\label{lem:order}
Let $H$ be a strong blow-up of an apexed 5-frame $F$. Suppose that $H$ is 5-holed. For each $s\in V(F)$, there is an ordering of $W_s$ such that every $v\in V(H)\setminus W_s$ is adjacent to an initial segment of this ordering. Moreover, the first vertex of $W_s$ in this ordering is complete to $W(N_F(s))$.
\end{lemma}
\begin{proof}
Fix $s\in V(F)$, and suppose that there exist $u,w\in V(H)\setminus W_s$ such that neither $N_H(u)\cap W_s$ nor $N_H(w)\cap W_s$ is contained in the other. Let $c,d\in W_s$ with $uc,dw\in E(H)$ and $ud,cw\notin E(H)$. If $uw\in E(H)$, then $ucdwu$ is a 4-hole. Thus $uw\notin E(H)$. Let $u\in W_p$ and $w\in W_r$. Since $uw\notin E(H)$ and $uc,dw\in E(H)$, we have $p,r\in N_F(s)$ and $p\ne r$. If $pr\in E(F)$, then $p,s,r$ induce a triangle in $F$. By Definition~\ref{def:strong}(iii), $W_p$ is complete to $W_r$, a contradiction. Hence $psr$ is an induced path, and by Lemma~\ref{lem:framefacts}(2) $F$ contains a 5-hole $psrr' p' p$.

By Definition~\ref{def:strong}(ii), there is a $u$--$w$ path with all its internal vertices in $W_{p'}\cup W_{r'}$. Let $Q$ be a shortest such path. Then $Q$ is induced, $|E(Q)|\geq3$, and $V(Q)\setminus\{u,w\}$ is anticomplete to $W_s$. Thus $Q$ and $ucdw$ form a hole of length at least six. Hence $\{N_H(v)\cap W_s:v\in V(H)\setminus W_s\}$ is linearly ordered by inclusion, and the required ordering exists by the observation in Section~\ref{sec:prelim}. By Definition~\ref{def:strong}(ii), the first vertex of $W_s$ is complete to $W_t$ for every $t\in N_F(s)$.
\end{proof}
For each $s\in V(F)$, let $w_s$ be the first vertex of $W_s$ in the ordering given by Lemma~\ref{lem:order}. The vertices $w_s$, called the representatives of the bags, induce a copy of $F$ under the map $s\mapsto w_s$. We identify $F$ with this copy and hence write $s$ for $w_s$. Let $G$ be a 5-holed graph containing $H$ as an induced subgraph, let $v\in V(G)\setminus V(H)$, and let $s\in V(F)$. Suppose that $v$ is complete to $W_s$, $N_H(v)\subseteq W(N_F[s])$, $N_H(v)\cap W_t\ne\emptyset$ for every $t\in N_F(s)$, and $v$ is complete to $W_t$ whenever $st$ belongs to a triangle of $F$. Then replacing $W_s$ by $W_s\cup\{v\}$ gives a larger induced strong blow-up of $F$, since Definition~\ref{def:strong}(i)--(iii) still hold.

\begin{lemma}\label{lem:vertex}
Let $H$ be a maximal induced strong blow-up of an apexed 5-frame $F$ in a centre-free 5-holed graph $G$. For every $v\in V(G)\setminus V(H)$, $N_H(v)$ is a clique or $N_H(v)\subseteq W(V(A^+))$ or $N_H(v)\subseteq W(V(B^+))$. If $A$ is disconnected, $N_H(v)$ is not a clique and $N_H(v)\subseteq W(V(A^+))$, then $N_H(v)\cap W_{a_i}=\emptyset$ for some $1\leq i\leq k$. The analogous assertion holds if $B$ is disconnected.
\end{lemma}
\begin{proof}
Put $X=N_H(v)$ and $M=\{s\in V(F):X\cap W_s\ne\emptyset\}$, and suppose $X$ is not a clique. First, suppose that $F[M]$ contains a 5-hole $t_1t_2t_3t_4t_5t_1$. For $1\leq i\leq5$, let $x_i\in X\cap W_{t_i}$, with $x_i=t_i$ whenever $t_i\in X$. We claim that $x_ix_{i+1}\in E(G)$ for every $i$ (subscripts modulo five). Otherwise, by Lemma~\ref{lem:order}, $x_i\ne t_i$ and $x_{i+1}\ne t_{i+1}$. In particular, $t_{i+1}\notin X$. Then $vx_it_{i+1}x_{i+1}v$ is a 4-hole, a contradiction. Hence $x_1x_2x_3x_4x_5x_1$ is a 5-hole to which $v$ is complete, a contradiction.

Let $p,r\in M$ be nonadjacent, and let $q$ be a common neighbour of $p,r$ in $F$. Let $x\in X\cap W_p$ and $z\in X\cap W_r$. If $vq\notin E(G)$, then $vxqzv$ is a 4-hole. Thus $q\in X$. In fact
\begin{equation}\label{eq:common}W_q\subseteq X.\end{equation}
Suppose $y\in W_q\setminus X$. By Definition~\ref{def:strong}(ii) and the choice of $p,r$, both $v$ and $y$ have a neighbour in each of $W_p,W_r$. Let $P_p$ and $P_r$ be shortest $v$--$y$ paths with all their internal vertices in $W_p$ and $W_r$, respectively. Then $|E(P_p)|,|E(P_r)|\in\{2,3\}$. Since $W_p$ is anticomplete to $W_r$, $P_p\cup P_r$ is a hole, necessarily of length five. The representative $q$ is adjacent to $v,y$ and all internal vertices of both paths, making it a 5-centre, a contradiction. This proves~\eqref{eq:common}.

The set $M$ is not a clique: otherwise a nonadjacent pair $u,w\in X$ belongs to two distinct bags $W_p,W_r$ with $pr\in E(F)$ lying in no triangle, so $M=\{p,r\}$. By Lemma~\ref{lem:framefacts}(1), $F$ has a 5-hole containing $p,r$. Replacing $p,r$ by $u,w$ in the four-edge $p$--$r$ path of this hole yields an induced path which, together with $v$, forms a 6-hole. By Lemma~\ref{lem:framefacts}(1) and~\eqref{eq:common}, any nonadjacent pair of $M$ has a common neighbour in $M$, so $F[M]$ is connected. It is also $P_4$-free. Suppose $p_1p_2p_3p_4$ is an induced path in $F[M]$ and $q\in M$ is a common neighbour of $p_1,p_4$. If $|N_F(q)\cap\{p_2,p_3\}|=1$, then $F$ contains a 4-hole. If $|N_F(q)\cap\{p_2,p_3\}|=2$, then $F[N_F(q)]$ contains an induced $P_4$, contrary to Lemma~\ref{lem:framefacts}(3). Otherwise $qp_1p_2p_3p_4q$ is a 5-hole in $F[M]$, a contradiction.

Since $F$ is $C_4$-free, $F[M]$ is a connected $(P_4,C_4)$-free graph. For every $xy\in E(F[M])$, either $N_{F[M]}[x]\subseteq N_{F[M]}[y]$ or $N_{F[M]}[y]\subseteq N_{F[M]}[x]$; otherwise $x,y$ together with a vertex in each of the two set differences induce a $P_4$ or a $C_4$. Let $s\in M$ have maximum degree in $F[M]$. Then $N_{F[M]}[x]\subseteq N_{F[M]}[s]$ for every $x\in N_{F[M]}(s)$. Since $F[M]$ is connected, $N_{F[M]}[s]=M$. Thus $M\subseteq N_F[s]$, and $W_s\subseteq X$ by applying~\eqref{eq:common} to a nonadjacent pair of $M$.

Suppose first that $s=a_0$. Then $X\subseteq W(V(A^+))$. If $X\cap W_{a_i}=\emptyset$ for some $i$, the assertion holds. Thus we may assume that $X\cap W_{a_i}\ne\emptyset$ for every $i$. If $a_i$ is nonisolated in $A$ and $y\in W_{a_i}\setm X$, choose a neighbour $a_j$ of $a_i$ in $A$ and a terminal $a_h$ in another component of $A$. Choose $z_j\in W_{a_j}\cap X$ and $z_h\in W_{a_h}\cap X$. Then $b_iyz_jvz_hb_hb_i$ is a 6-hole. Thus $W_{a_i}\subseteq X$ whenever $a_i$ is nonisolated in $A$. Replacing $W_{a_0}$ by $W_{a_0}\cup\{v\}$ yields a larger induced strong blow-up of $F$, contrary to maximality.

We may now assume by symmetry that $s=a_i$. If $b_i\notin M$, then $X\subseteq W(V(A^+))$. When $a_0$ exists, $v$ is anticomplete to every terminal bag in another component of $A$. In either case the assertion holds. Assume $b_i\in M$ and let $u\in W_{b_i}\cap X$. Since $M$ is not a clique, $M\cap N_{A^+}(a_i)\ne\emptyset$. If $a_i$ is isolated in $A$, then $a_0\in M$, and neither edge incident with $a_i$ belongs to a triangle. Replacing $W_{a_i}$ by $W_{a_i}\cup\{v\}$ contradicts maximality.

Suppose $a_i$ is nonisolated and $a_0$ exists. If $a_0\notin M$, choose $z_j\in X\cap W_{a_j}$ at a neighbour $a_j$ of $a_i$ and a terminal $a_h$ in a different component. Then $uvz_ja_0a_hb_hu$ is a 6-hole. Thus $a_0\in M$; fix $z_0\in W_{a_0}\cap X$. For any $a_j\in N_A(a_i)$, if $y\in W_{a_j}\setm X$, then $uvz_0yb_jcu$ is a 6-hole, where $c$ is a common neighbour of $b_i,b_j$ in $B$ (chosen among the representatives). Hence $W_{a_j}\subseteq X$ for every such $j$. If $y_0\in W_{a_0}\setm X$, let $a_j\in N_A(a_i)$, let $z_j\in W_{a_j}\subseteq X$, and let $a_h$ belong to a component of $A$ different from that containing $a_i$. Then $uvz_jy_0a_hb_hu$ is a 6-hole. Thus replacing $W_{a_i}$ by $W_{a_i}\cup\{v\}$ yields a larger induced strong blow-up of $F$, a contradiction.

Finally suppose $A$ is 2-connected. Since $A$ has two universal vertices, $A[N_A(a_i)]$ is connected and has at least two vertices. Let $a_j,a_h$ be adjacent vertices of this neighbourhood. If $z_j\in W_{a_j}\cap X$ and $y\in W_{a_h}\setm X$, take a common neighbour $c$ of $b_i,b_h$ in $B^+$. We have $c\ne b_j$ since $a_j$ is adjacent to both $a_i,a_h$. Then $uvz_jyb_hcu$ is a 6-hole. Thus $W_{a_j}\cap X\ne\emptyset$ implies $W_{a_h}\subseteq X$. By interchanging $a_j$ and $a_h$, we obtain that $W_{a_h}\cap X\ne\emptyset$ implies $W_{a_j}\subseteq X$. Consequently, either $(W_{a_j}\cup W_{a_h})\cap X=\emptyset$ or $W_{a_j}\cup W_{a_h}\subseteq X$. Since $A[N_A(a_i)]$ is connected and $M\cap N_A(a_i)\ne\emptyset$, we have $W_{a_j}\subseteq X$ for all $a_j\in N_A(a_i)$. Thus replacing $W_{a_i}$ by $W_{a_i}\cup\{v\}$ yields a larger induced strong blow-up of $F$, contrary to maximality.
\end{proof}

\begin{proposition}\label{prop:side}
Let $G$ be a connected centre-free 5-holed graph with no clique cutset. Let $F$ be an apexed 5-frame in $G$ with the maximum number of bars, and let $H$ be a maximal induced strong blow-up of $F$. For every component $C$ of $G-V(H)$, either $N_H(C)\subseteq W(V(A^+))$ or $N_H(C)\subseteq W(V(B^+))$.
\end{proposition}
\begin{proof}
Suppose that $N_H(C)$ meets both $W(V(A^+))$ and $W(V(B^+))$ for some component $C$ of $G-V(H)$. Since $G$ has no clique cutset, $N_H(C)$ is not a clique. If $N_H(C)\subseteq W_{a_i}\cup W_{b_i}$ for some $i$, let $u\in W_{a_i}\cap N_H(C)$ and $w\in W_{b_i}\cap N_H(C)$ with $uw\notin E(G)$, and let $P$ be a shortest $u$--$w$ path with all its internal vertices in $V(C)$. By Lemma~\ref{lem:framefacts}(1), $F$ has a 5-hole containing $a_i,b_i$. Replacing $a_i,b_i$ by $u,w$ in the four-edge $a_i$--$b_i$ path of this hole yields an induced $u$--$w$ path $Q$. Since $N_H(C)\subseteq W_{a_i}\cup W_{b_i}$, $V(Q)\setminus\{u,w\}$ is anticomplete to $V(C)$. Thus $P\cup Q$ is a hole of length at least six.

Otherwise there exist $p\in V(A^+)$ and $r\in V(B^+)$ with $pr\notin E(F)$, and vertices $u\in W_p\cap N_H(C)$ and $w\in W_r\cap N_H(C)$. Let $F'=G[(V(F)\setminus\{p,r\})\cup\{u,w\}]$. By Lemma~\ref{lem:order}, $N_F(p)=N_{F'}(u)$ and $N_F(r)=N_{F'}(w)$, and $uw\notin E(G)$ by Definition~\ref{def:strong}(i). Thus $F'\cong F$. Without loss of generality, suppose that the apex of $F'$ is on the $A$-side. By Lemma~\ref{lem:vertex}, for each $v\in V(C)$, $N_{F'}(v)$ is a clique or is contained in one side of $F'$. Moreover, $N_{F'}(v)$ cannot be the whole side containing the apex: that side is not a clique, and a nonclique $N_H(v)$ on that side is disjoint from some terminal bag. Hence Lemma~\ref{lem:path} applies to $F',C$. But $\{u,w\}\subseteq N_{F'}(C)$ and $uw\notin E(G)$, so $N_{F'}(C)$ is crossing, a contradiction.
\end{proof}

\section{Reduction to two borders}\label{sec:border}
\begin{defn}\label{def:border}
We recall the notion of a border from~\cite{cook}. Let $A$ be a threshold graph on at least three vertices contained in a connected graph $J$. The vertices of $A$ are the terminals of the border. For each $t\in V(A)$ let $W_t$ be an ordered nonempty clique (a terminal bag) with first vertex $t$, the cliques being pairwise disjoint. The triple $(J,A,(W_t:t\in V(A)))$ is a \emph{border} if:
\begin{enumerate}[label=(\roman*),nosep]
\item for distinct $s,t\in V(A)$, $W_s$ is complete to $W_t$ if $st\in E(A)$ and anticomplete to $W_t$ otherwise;
\item $J$ has no 4-hole or 5-hole;
\item every vertex of $V(J)\setm W(V(A))$ has two nonadjacent neighbours in $V(A)$;
\item for every induced path $P=p_1\cdots p_n$ in $J$ with $n\geq4$, $p_1\in W_s$ and $p_n\in W_t$ for $s,t\in V(A)$, we have $(V(P)\setminus\{p_1,p_n\})\cap(W_s\cup W_t)\ne\emptyset$;
\item every vertex outside $W_t$ in $J$ is adjacent to an initial segment of $W_t$.
\end{enumerate}
\end{defn}

\begin{lemma}\label{lem:border}
Let $G$ be a connected centre-free 5-holed graph with no clique cutset, let $F$ be an apexed 5-frame in $G$ with the maximum number of bars, and let $H$ be a maximal induced strong blow-up of $F$. Then $V(G)$ has a partition into the vertex sets of two borders $J_A,J_B$ with terminal graphs $A,B$ and the same terminal bags $W_t$ as in $H$. We have $E(G[V(J_A),V(J_B)])=\bigcup_{i=1}^k E(G[W_{a_i},W_{b_i}])$. Moreover, for each $t\in V(A)\cup V(B)$, the sets $N_G(v)\cap W_t$ ($v\in V(G)\setminus W_t$) are initial segments of a common ordering of $W_t$, which is also the ordering in its border.
\end{lemma}
\begin{proof}
We choose the representatives of $H$ as in Lemma~\ref{lem:order} and put $T_A=W(V(A))$, $T_B=W(V(B))$. By Proposition~\ref{prop:side}, for each component $C$ of $G-V(H)$, $N_H(C)\subseteq W(V(A^+))$ or $N_H(C)\subseteq W(V(B^+))$. Let $J_A$ be the subgraph induced by $W(V(A^+))$ and all components $C$ of $G-V(H)$ with $N_H(C)\subseteq W(V(A^+))$. Define $J_B$ analogously using $B^+$. Put $X=V(J_A)\setminus T_A$ and $Y=V(J_B)\setminus T_B$. Thus $T_A,T_B,X,Y$ partition $V(G)$, and
\begin{equation}\label{eq:anticomplete}
X\text{ is anticomplete to }T_B\cup Y,\qquad
Y\text{ is anticomplete to }T_A\cup X.
\end{equation}
By symmetry, it suffices to verify the conditions for $J_A$.

Let $V_A=\{v\in X:N_G(v)\cap T_A\text{ is not a clique}\}$ and $U_A=X\setminus V_A$. If $a_0$ exists, $W_{a_0}\subseteq V_A$ by Definition~\ref{def:strong}(ii) and the disconnectedness of $A$. Let $d$ be a universal vertex of $A^+$ among the representatives. By Lemma~\ref{lem:order}, $T_A\setminus\{d\}\subseteq N_G(d)$. Also $V_A\setminus\{d\}\subseteq N_G(d)$: if $v\in V_A\setminus\{d\}$ and $vd\notin E(G)$, then $dv_1vv_2d$ is a 4-hole for any nonadjacent $v_1,v_2\in N_G(v)\cap T_A$.

\claim{Claim 1. An induced path with both ends in $T_A$ and all its internal vertices in $X$ has length at most two.}
Let $P$ be such a path with ends $u\in W_{a_i}$ and $v\in W_{a_j}$. If $uv\in E(G)$, then $|E(P)|=1$. Hence we may assume $uv\notin E(G)$. By Definition~\ref{def:strong}(iii), $a_ia_j\notin E(F)$, so $b_ib_j\in E(F)$. By Lemma~\ref{lem:order}, $ub_ib_jv$ is an induced path. By~\eqref{eq:anticomplete}, $\{b_i,b_j\}$ is anticomplete to $X$. The union of $P$ and $ub_ib_jv$ is a 5-hole, so $|E(P)|=2$. This proves Claim 1.

\claim{Claim 2. $U_A=\emptyset$.}
Suppose that $C$ is a component of $G[U_A]$. We have $N_G(C)\subseteq T_A\cup V_A$. Since $T_B\ne\emptyset$, $T_B$ is anticomplete to $V(C)$, and $G$ has no clique cutset, $N_G(C)$ is not a clique. Let $u,v\in N_G(C)$ with $uv\notin E(G)$, and let $P$ be a shortest $u$--$v$ path with all its internal vertices in $V(C)$.

If $u,v\in T_A$, then by Claim 1, $P=uwv$ for some $w\in V(C)\cap V_A$, a contradiction. Suppose $u\in T_A$ and $v\in V_A$. Let $x,y\in T_A\cap N_G(v)$ with $xy\notin E(G)$. At least one, say $x$, is nonadjacent to $u$, since otherwise $uxvyu$ is a 4-hole. A shortest $u$--$x$ path in $G[V(P)\cup\{x\}]$ has all its internal vertices in $X$, so has length two by Claim 1. Since $uv\notin E(G)$, this path is $uwx$ for some $w\in V(C)\cap V_A$, a contradiction.

Now suppose $u,v\in V_A$. Let $x,y\in T_A\cap N_G(u)$ and $x',y'\in T_A\cap N_G(v)$ with $xy,x'y'\notin E(G)$ and $|\{x,y\}\cap\{x',y'\}|$ maximum. Since $uv\notin E(G)$ and $G$ is $C_4$-free, $|N_G(v)\cap\{x,y\}|\leq1$ and $|N_G(u)\cap\{x',y'\}|\leq1$. We may assume $vx,ux'\notin E(G)$. If $\{x,y\}\cap\{x',y'\}\ne\emptyset$, then $y=y'$. In this case, if $xx'\in E(G)$, then $xuyvx'x$ is a 5-hole and $d$ is a 5-centre, a contradiction. Thus $xx'\notin E(G)$. By Claim 1, a shortest $x$--$x'$ path in $G[V(P)\cup\{x,x'\}]$ has length two; its internal vertex belongs to $V(C)\cap V_A$, a contradiction.

We may therefore assume that $x,y,x',y'$ are distinct. Since $G$ is $C_4$-free, there exist $z\in\{x,y\}$ and $z'\in\{x',y'\}$ with $zz'\notin E(G)$. The maximality of $|\{x,y\}\cap\{x',y'\}|$ implies $uz',vz\notin E(G)$. As before, a shortest $z$--$z'$ path in $G[V(P)\cup\{z,z'\}]$ has length two and its internal vertex belongs to $V(C)\cap V_A$, a contradiction. This proves Claim 2.

By Claim 2, $N_{J_A}[d]=V(J_A)$. Thus $J_A$ is connected and chordal, since otherwise $d$ is a 5-centre.

\claim{Claim 3. If $P=p_1\cdots p_n$ is an induced path in $J_A$ with $n\geq4$, $p_1\in W_{a_i}$ and $p_n\in W_{a_j}$, then $p_2\in W_{a_i}$ or $p_{n-1}\in W_{a_j}$.}
Put $u=p_1$ and $v=p_n$. Since $uv\notin E(G)$, we have $a_ia_j\notin E(F)$ and $b_ib_j\in E(F)$. If $(V(P)\setminus\{u,v\})\cap(W_{a_i}\cup W_{a_j})=\emptyset$, then the union of $P$ and $ub_ib_jv$ is a hole of length at least six: by~\eqref{eq:anticomplete} and the matching of the terminal labels, $V(P)\setminus\{u,v\}$ is anticomplete to $\{b_i,b_j\}$. Hence $(V(P)\setminus\{p_1,p_n\})\cap(W_{a_i}\cup W_{a_j})\ne\emptyset$. Since both bags are cliques and $P$ is induced, $p_2\in W_{a_i}$ or $p_{n-1}\in W_{a_j}$. This proves Claim 3.

\claim{Claim 4. There is no induced path $v_1v_2v_3v_4$ in $G$ with $v_2,v_3\in W_{a_i}$.}
Suppose such a path exists. Both $v_1,v_4$ are mixed on $W_{a_i}$. If $v_1\notin X$, Definition~\ref{def:strong} and~\eqref{eq:anticomplete} imply that $v_1\in W_{b_i}$; then $v_4\in X=V_A$, as $v_1,v_4$ are nonadjacent. Let $x,y\in N_G(v_4)\cap T_A$ with $xy\notin E(G)$. They cannot both be adjacent to $v_2$, since $v_2,v_4$ are nonadjacent and there is no 4-hole. We may assume $xv_2\notin E(G)$ and $x\in W_{a_j}$. Since same-side terminal bags are complete or anticomplete and $x\ne v_2$, we have $j\ne i$ and $a_i,a_j$ nonadjacent. Now $v_1v_2v_3v_4xb_jv_1$ is a 6-hole: $x$ is anticomplete to $W_{a_i}$, $b_j$ is anticomplete to $X$, and the only possible cross-edges of the terminal bags are matched ones. This is a contradiction. By reversing the path, we deduce that $v_1,v_4\in X$.

Let $x,y\in N_G(v_1)\cap T_A$ with $xy\notin E(G)$. We claim that one of $x,y$ is anticomplete to $\{v_3,v_4\}$. If one of $x,y$ is $v_2$, say $x=v_2$, then $y$ is anticomplete to $W_{a_i}$ by Definition~\ref{def:strong}(i),(iii), and $yv_4\in E(G)$ would imply that $y,v_1,v_2,v_3,v_4$ induce a 5-hole in $J_A$. Hence we may assume $x,y\ne v_2$. Since $J_A$ is chordal, $|N_G(v_3)\cap\{x,y\}|\leq1$. If neither $x$ nor $y$ is adjacent to $v_3$, then $|N_G(v_4)\cap\{x,y\}|\leq1$, since otherwise $xv_1yv_4x$ is a 4-hole. If $xv_3\in E(G)$ and $yv_3\notin E(G)$, then $yv_4\in E(G)$ yields either the 4-hole $xv_1yv_4x$ (if $xv_4\in E(G)$) or the 5-hole $xv_3v_4yv_1x$ (otherwise), both in $J_A$. This proves the claim. Let $x_1\in T_A\cap N_G(v_1)$ with $N_G(x_1)\cap\{v_3,v_4\}=\emptyset$. By symmetry, there exists $x_4\in T_A\cap N_G(v_4)$ with $N_G(x_4)\cap\{v_1,v_2\}=\emptyset$.

The six vertices $x_1,v_1,v_2,v_3,v_4,x_4$ are distinct. Let $P$ be the path obtained from $x_1v_1v_2v_3v_4x_4$ by deleting $v_1$ if $x_1v_2\in E(G)$ and $v_4$ if $x_4v_3\in E(G)$. Then $3\leq |E(P)|\leq5$, and the only possible chord of $P$ is $x_1x_4$. If $x_1x_4\in E(G)$, $P$ together with $x_1x_4$ forms a hole in $J_A$, a contradiction. Thus $P$ is induced. Since $v_1,v_4\in X$, $x_1\notin W_{a_i}$ and $x_4\notin W_{a_i}$ (as $x_1v_3,x_4v_2\notin E(G)$), neither end of $P$ lies in the same terminal bag as its neighbour on $P$. This contradicts Claim 3. This proves Claim 4.

Let $t\in V(A)$. Suppose there exist $u,v\in V(G)\setminus W_t$ such that neither $N_G(u)\cap W_t$ nor $N_G(v)\cap W_t$ is contained in the other. Let $p,q\in W_t$ with $up,vq\in E(G)$ and $uq,vp\notin E(G)$. If $uv\in E(G)$, then $upqvu$ is a 4-hole; otherwise $upqv$ is an induced path, contrary to Claim 4. Hence $\{N_G(v)\cap W_t:v\in V(G)\setminus W_t\}$ is linearly ordered by inclusion. By the observation in Section~\ref{sec:prelim}, $W_t$ has an ordering in which every $N_G(v)\cap W_t$ ($v\in V(G)\setminus W_t$) is an initial segment. Let $t^*$ be its first vertex. By Definition~\ref{def:strong}(i),(iii), the map $t\mapsto t^*$ preserves all adjacencies and nonadjacencies of $A$. By Claim 2, for every $v\in X$ there exist $a_i,a_j$ with $a_ia_j\notin E(A)$ and $N_G(v)\cap W_{a_i},N_G(v)\cap W_{a_j}\ne\emptyset$. Thus $a_i^*,a_j^*\in N_G(v)$ and $a_i^*a_j^*\notin E(G)$. With the new representatives, Definition~\ref{def:border}(i) follows from Definition~\ref{def:strong}(i),(iii). Since $J_A$ is chordal, Definition~\ref{def:border}(ii) holds. Conditions (iii), (iv) and (v) of Definition~\ref{def:border} follow from Claim 2, Claim 3 and the new orderings, respectively.

By symmetry, we obtain the corresponding orderings on the $B$-side. By Definition~\ref{def:strong}(ii), $a_i^*b_i^*\in E(G)$ for every $1\leq i\leq k$, since $N_G(a_i^*)\cap W_{b_i}$ is a nonempty initial segment of $W_{b_i}$. By~\eqref{eq:anticomplete} and Definition~\ref{def:strong}(i), $E(G[V(J_A),V(J_B)])=\bigcup_{i=1}^k E(G[W_{a_i},W_{b_i}])$. We identify each terminal $t$ with $t^*$.
\end{proof}

\section{5-frameworks}\label{sec:framework}
An arborescence is a rooted tree with edges directed away from its root. For $u,v\in V(R)$, where $R$ is an arborescence, $u$ is an ancestor of $v$ and $v$ is a descendant of $u$ if $u$ belongs to the directed path from the root of $R$ to $v$. Two vertices are comparable if one is an ancestor of the other. For a nonroot vertex $v$, its parent is the unique vertex $u$ with a directed edge from $u$ to $v$. A leaf is a vertex of outdegree zero other than the root. We denote the root and the set of leaves of an arborescence $R$ by $r(R)$ and $L(R)$, respectively. For an arborescence $R$, its \emph{undirected transitive closure}, denoted by $\operatorname{cl}(R)$, is the graph on $V(R)$ in which distinct vertices $u,v$ are adjacent if and only if $u$ and $v$ are comparable in $R$.

\begin{figure}[htbp]
\centering
\begin{tikzpicture}[scale=.80,auto=left]
\tikzstyle{every node}=[inner sep=1.5pt, fill=black,circle,draw]

\node (a0) at (0,2) {};
\node (a1) at (1,2) {};
\node (a2) at (2,2) {};
\node (a3) at (3,2) {};
\node (a4) at (4,2) {};
\node (a5) at (6,2) {};
\node (a6) at (7,2) {};
\node (a7) at (8,2) {};
\node (a8) at (9,2) {};
\node (a9) at (10,2) {};
\node (a10) at (11,2) {};
\node (b1) at (1,0) {};
\node (b2) at (2,0) {};
\node (b3) at (3,0) {};
\node (b4) at (4,0) {};
\node (b5) at (6,0) {};
\node (b6) at (7,0) {};
\node (b7) at (8,0) {};
\node (b8) at (9,0) {};
\node (b9) at (10,0) {};
\node (b10) at (11,0) {};

% For ell=5, every bar is a single edge.
\foreach \i in {1,...,10}
\draw (a\i) to (b\i);

\draw[fill=gray] (a0) to [bend left=20] (a9) to [bend left=10] (a10) to [bend right=23] (a0);
\draw[fill=gray] (a3) to [bend left=22] (a8) to [bend right=17] (a3);
\draw[fill=gray] (a4) to [bend left=20] (a5) to [bend left=10] (a6) to [bend left=10] (a7) to [bend right=20] (a4);

\draw[fill=gray] (b9) to [bend left=23] (b1) to [bend right=10] (b2) to [bend right=10] (b3) to [bend right=20] (b9);
\draw[fill=gray] (b8) to [bend left=20] (b4) to [bend right=10] (b8);

\node (a0) at (0,2) {};
\node (a1) at (1,2) {};
\node (a2) at (2,2) {};
\node (a3) at (3,2) {};
\node (a4) at (4,2) {};
\node (a5) at (6,2) {};
\node (a6) at (7,2) {};
\node (a7) at (8,2) {};
\node (a8) at (9,2) {};
\node (a9) at (10,2) {};
\node (a10) at (11,2) {};
\node (b1) at (1,0) {};
\node (b2) at (2,0) {};
\node (b3) at (3,0) {};
\node (b4) at (4,0) {};
\node (b5) at (6,0) {};
\node (b6) at (7,0) {};
\node (b7) at (8,0) {};
\node (b8) at (9,0) {};
\node (b9) at (10,0) {};
\node (b10) at (11,0) {};

\tikzstyle{every node}=[]
\draw (a0) node [below right] {\footnotesize$a_{0}$};
\draw (a1) node [below right] {\footnotesize$a_{1}$};
\draw (a2) node [below right] {\footnotesize$a_{2}$};
\draw (a3) node [below right] {\footnotesize$a_{3}$};
\draw (a4) node [below right] {\footnotesize$a_{4}$};
\draw (a5) node [below right] {\footnotesize$a_{5}$};
\draw (a6) node [below right] {\footnotesize$a_{6}$};
\draw (a7) node [below right] {\footnotesize$a_{7}$};
\draw (a8) node [below right] {\footnotesize$a_{8}$};
\draw (a9) node [below right] {\footnotesize$a_{9}$};
\draw (a10) node [below right] {\footnotesize$a_{10}$};
\draw (b1) node [above right] {\footnotesize$b_{1}$};
\draw (b2) node [above right] {\footnotesize$b_{2}$};
\draw (b3) node [above right] {\footnotesize$b_{3}$};
\draw (b4) node [above right] {\footnotesize$b_{4}$};
\draw (b5) node [above right] {\footnotesize$b_{5}$};
\draw (b6) node [above right] {\footnotesize$b_{6}$};
\draw (b7) node [above right] {\footnotesize$b_{7}$};
\draw (b8) node [above right] {\footnotesize$b_{8}$};
\draw (b9) node [above right] {\footnotesize$b_{9}$};
\draw (b10) node [above right] {\footnotesize$b_{10}$};

\begin{scope}[thick, decoration={
    markings,
    mark=at position 0.5 with {\arrow{>}}}
    ]
    \draw[postaction={decorate}] (4,3.1) to (a1);
    \draw[postaction={decorate}] (5.5,2.6) to (a4);
    \draw[postaction={decorate}] (7.3,-0.8) to (b8);
    \draw[postaction={decorate}] (6.8,-0.3) to (b7);

\foreach \from/\to in {a1/a2,a2/a3, b10/b9, b7/b6,b6/b5}
\draw[postaction={decorate}] (\from) to (\to);
\end{scope}
\end{tikzpicture}
\caption{A 5-framework with $m=4$ and $k=10$. The shaded regions represent tents, whose internal arborescences are not shown; the vertical edges are the bars.}
\label{fig:framework}
\end{figure}
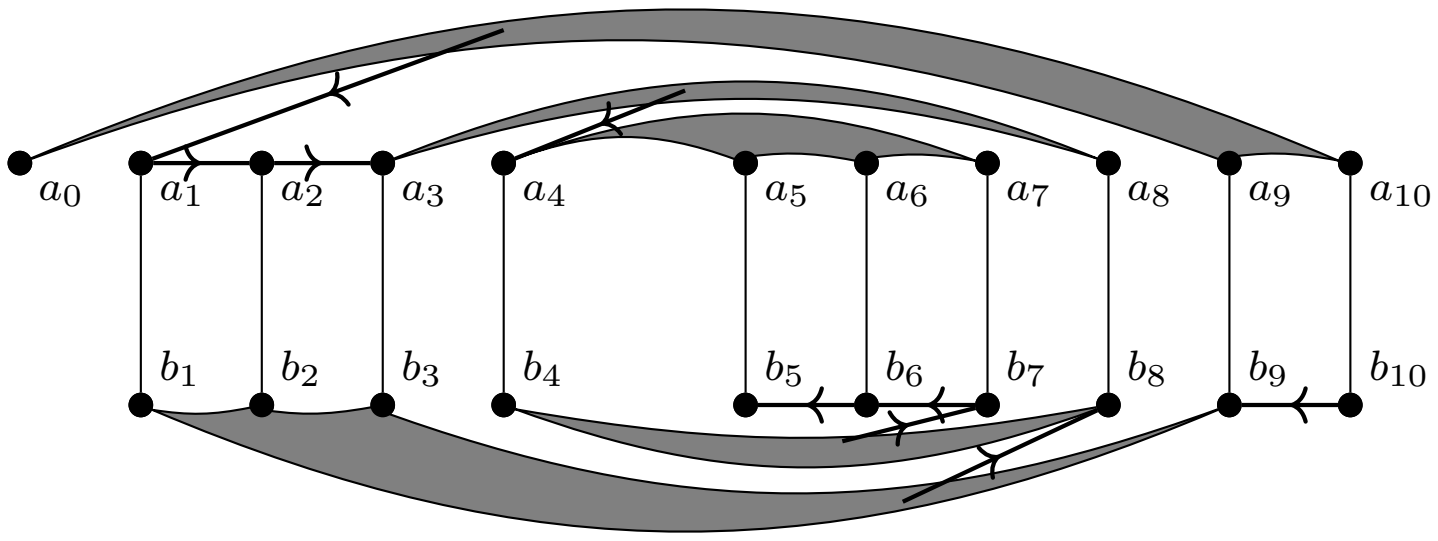

\begin{defn}\label{def:framework}
A \emph{5-framework} is an odd $\ell$-framework as defined in~\cite[Section 1]{cook}, with $\ell=5$. The two disjoint arborescences $T,S$ have roots $a_0,b_k$, respectively, and contain distinguished vertices $a_0,a_1,\ldots,a_k$ and $b_1,\ldots,b_k$, where $k\geq3$. The bars are the edges $a_ib_i$ ($1\leq i\leq k$). Their ends are the terminals, and $a_i,b_i$ are mates. For some $0\leq m<k$, the directed $a_0$--$a_m$ path in $T$ and the directed $b_k$--$b_{m+1}$ path in $S$ are called the \emph{upper spine} and \emph{lower spine}, respectively. They contain $a_0,a_1,\ldots,a_m$ and $b_k,b_{k-1},\ldots,b_{m+1}$ in these orders. The vertices $a_1,\ldots,a_m$ and $b_{m+1},\ldots,b_k$ are the \emph{spine terminals}.

The bases of the upper tents are the vertex sets of nonempty consecutive subsequences partitioning $a_k,a_{k-1},\ldots,a_{m+1}$, taken in that order. Similarly, the bases of the lower tents are the vertex sets of nonempty consecutive subsequences partitioning $b_1,\ldots,b_m$, taken in that order. Each tent is an arborescence with root (apex) and nonempty leaf set (base). The upper and lower tents alternate, starting with the upper tent rooted at $a_0$. If an upper tent is not the last tent in this order and $a_i$ is the terminal of smallest index in its base, then the next lower tent has apex $b_i$. Similarly, if a lower tent is not the last tent and $b_j$ is the terminal of largest index in its base, then the next upper tent has apex $a_j$. Before joining, the tents are pairwise vertex-disjoint; their only distinguished vertices are their apex and base vertices. To form $T$, for $1\leq i\leq m$ we add the edge directed from $a_{i-1}$ to $a_i$, or from a nonleaf vertex of the tent rooted at $a_{i-1}$ to $a_i$ if such a tent exists. For $m+1\leq i<k$, we add the edge directed from $b_{i+1}$ to $b_i$, or from a nonleaf vertex of the tent rooted at $b_{i+1}$ to $b_i$ if such a tent exists. The arborescences consist of the tents, the distinguished vertices and these added edges.

Either $L(T)=\{a_{m+1},\ldots,a_k\}$ and $L(S)=\{b_1,\ldots,b_{m+1}\}$, or $L(T)=\{a_m,\ldots,a_k\}$ and $L(S)=\{b_1,\ldots,b_m\}$. The latter case requires $m\geq1$. When $m=0$, the upper spine consists of $a_0$ and there are no lower tents. See Figure~\ref{fig:framework}, obtained from the example in~\cite[Figure 2]{cook} by shortening the bars to single edges.
\end{defn}

The \emph{skeleton} of the framework is $D=\operatorname{cl}(T)\cup\operatorname{cl}(S)\cup\bigcup_{i=1}^k a_ib_i$, with sides $\operatorname{cl}(T)$ and $\operatorname{cl}(S)$. For distinct $i,j$, exactly one of $a_ia_j,b_ib_j$ is an edge of $D$ by~\cite[(1.1)]{cook}.

Our blow-up definition follows the initial-segment formulation in~\cite[Section 1]{cook}, but does not require $\delta(G[W_s,W_t])\geq1$ for every $st\in E(D)$; see also~\cite[Chapter 3]{horsfield}. \begin{defn}\label{def:coherent}
A \emph{coherent blow-up} of a 5-framework is a graph $G$ with a partition into ordered nonempty cliques $W_t$ (bags) indexed by the vertices $t$ of $D$, satisfying the following conditions (the sides of $G$ are $G[W(V(T))]$ and $G[W(V(S))]$):
\begin{enumerate}[label=(\roman*),nosep]
\item $t$ is the first vertex of $W_t$, the first vertices induce $D$, and $W_t=\{t\}$ unless $t$ is a terminal. Every $v\in V(G)\setminus W_t$ is adjacent to an initial segment of the ordering of $W_t$.
\item For every $st\in E(D)$ with $s,t$ both upper terminals or both lower terminals, $W_s$ is complete to $W_t$. If $t$ is a spine terminal or $t=a_0$, the bag $W_t$ is complete to every other bag whose label is comparable with $t$ in the same arborescence.
\item For a leaf $t$ of a tent with apex $a$, let $z_1,\ldots,z_h$ be the internal vertices of the $a$--$t$ path, in that order. Let $R$ be the arborescence ($T$ or $S$) containing this tent, and let $R_a,R_t$ be the directed paths from $r(R)$ to $a,t$, respectively. Then $W_t$ is complete to $V(R_a)$, anticomplete to $W_s$ for every label $s$ on its side with $s\notin V(R_t)$, and each vertex of $W_t$ is adjacent to an initial segment of $z_1,\ldots,z_h$.
\end{enumerate}
\end{defn}

By Definition~\ref{def:coherent}(i), $W_s$ is anticomplete to $W_t$ whenever $s,t$ are distinct and $st\notin E(D)$.

\begin{lemma}\label{lem:suff}
Every coherent blow-up of a 5-framework is 5-holed and centre-free.
\end{lemma}
\begin{proof}
Let $G$ be a coherent blow-up of a 5-framework. For each $t\in V(D)$, let $u_t\in W_t$. Fix $R\in\{T,S\}$ and put $U_R=\{u_t:t\in V(R)\}$. We claim that $G[U_R]$ is the undirected transitive closure of an arborescence. Indeed, by Definition~\ref{def:coherent}(i),(ii), adjacency between the chosen vertices whose labels are not tent leaves agrees with adjacency in $\operatorname{cl}(R)$. By Definition~\ref{def:coherent}(ii),(iii), if $t$ is a tent leaf, then the neighbours of $u_t$ in $U_R$ correspond precisely to an initial segment of the directed path from $r(R)$ to the parent of $t$, containing at least $r(R)$. In particular no two chosen vertices with tent-leaf labels are adjacent. For each tent leaf $t$, replace its incoming edge in $R$ by the edge from the last vertex of this initial segment to $t$. All other tree edges remain unchanged. The resulting digraph is an arborescence, and its undirected transitive closure is $G[U_R]$ under the correspondence $t\mapsto u_t$.

The undirected transitive closure of an arborescence is chordal and $P_4$-free: every connected induced subgraph has a universal vertex, namely its vertex closest to the root. Thus $G[U_T]$ and $G[U_S]$ are chordal and $P_4$-free for every choice of the $u_t$.

Let $C$ be a hole of $G$. By Definition~\ref{def:coherent}(i) and the observation preceding Lemma~\ref{lem:cycle}, $C$ meets each bag at most once. Choose the $u_t$ so that $V(C)\subseteq U_T\cup U_S$. Since both sides of this induced subgraph are chordal, $C$ has a positive even number of edges between the sides. These edges have the form $u_{a_i}u_{b_i}$. If there are at least four, consider the first and third of them in cyclic order, with indices $i,j$. By the framework property, exactly one of $a_ia_j,b_ib_j$ belongs to $E(D)$; by Definition~\ref{def:coherent}(ii), the corresponding chosen vertices are adjacent in $G$, giving a chord of $C$. Hence $C$ contains exactly two such edges, say $u_{a_i}u_{b_i}$ and $u_{a_j}u_{b_j}$. Exactly one of $u_{a_i}u_{a_j},u_{b_i}u_{b_j}$ is an edge of $G$. Since both sides are $P_4$-free on the chosen vertices, the two induced paths of $C$ on its sides have lengths one and two. Therefore $|E(C)|=5$.

In particular, $C$ meets at least two terminal bags on each side. By Definition~\ref{def:coherent}(i), a vertex has neighbours in at most one bag on the opposite side. Hence no vertex is complete to $V(C)$, and $G$ is centre-free.
\end{proof}

{
\begin{defn}\label{def:basis}
Following~\cite[Section 9]{cook}, a \emph{basis} of a border $(J,A,(W_t:t\in V(A)))$ is an arborescence $R$ with $V(R)=V(A)\cup(V(J)\setminus W(V(A)))$ satisfying:
\begin{enumerate}[label=(\roman*),nosep]
\item $\operatorname{cl}(R)=J[V(R)]$ and $L(R)\subseteq V(A)$;
\item $r(R)\in V(A)$ if and only if $A$ is connected;
\item for $t\in V(A)\setminus\{r(R)\}$, its parent belongs to $V(A)$ or has outdegree at least two;
\item for $t\in V(A)\setminus L(R)$, no vertex of $V(J)\setminus W_t$ is mixed on $W_t$;
\item for $t\in L(R)$, let $P$ be the directed path from $r(R)$ to the parent of $t$. For every $v\in W_t$, there is an initial subpath $P_v$ of $P$ containing $r(R)$ and $V(P)\cap V(A)$ such that $N_J(v)\setminus W_t=\bigcup_{s\in V(P_v)}W_s$, where $W_s=\{s\}$ for $s\in V(R)\setminus V(A)$.
\end{enumerate}
\end{defn}

A \emph{split} $(Q,L)$ of $A$ is a partition of $V(A)$ into a clique $Q$ and a stable set $L$. A $(Q,L)$-spine of a basis $T$ is a directed path $R$ starting at the root $r(T)$ and ending in $Q\cup\{r(T)\}$, such that $V(R)\cap V(A)=Q$ and the leaves of $T$ outside $R$ are precisely the vertices of $L$.

\begin{lemma}[{\cite[(9.8)]{cook}}]\label{lem:cookbasis}
For every border $(J,A,(W_t:t\in V(A)))$ and every split $(Q,L)$ of $A$, there exists a basis with a $(Q,L)$-spine.
\end{lemma}

For distinct vertices $u,v$ in a graph $K$, we say that $u$ \emph{dominates} $v$ in $K$ if $N_K[v]\subseteq N_K[u]$. For a threshold graph $A$, let $Q(A)$ be the set of vertices that dominate another vertex, and let $L(A)=V(A)\setminus Q(A)$.

\begin{lemma}[{\cite[(10.1)]{cook}}]\label{lem:cooksplit}
If $A$ is a threshold graph with at least two vertices, then $Q(A)$ is a clique, $L(A)$ is a stable set, and $Q(\overline A)=L(A)$.
\end{lemma}}

\begin{lemma}\label{lem:compose}
Let $G$ be as in Lemma~\ref{lem:border}, and let $J_A,J_B$ be the borders obtained there. Then $G$ is a coherent blow-up of a 5-framework.
\end{lemma}
\begin{proof}
Assume that $A$ is disconnected. By Lemmas~\ref{lem:cooksplit} and~\ref{lem:cookbasis}, $J_A$ has a basis $T$ with a $(Q(A),L(A))$-spine. By Definition~\ref{def:basis}(ii), $r(T)\notin V(A)$; write $a_0=r(T)$, not necessarily the original representative of the apex of $F$. Let $a_1,\ldots,a_m$ be the vertices of $Q(A)$ in the order in which they occur on its spine. The remaining terminals of $A$ are $a_{m+1},\ldots,a_k$. By Lemma~\ref{lem:cooksplit}, the vertices of $Q(B)$ are the mates of these remaining terminals. By Lemma~\ref{lem:cookbasis}, $J_B$ has a basis $S$ with a $(Q(B),L(B))$-spine. Let $b_k,b_{k-1},\ldots,b_{m+1}$ be the vertices of $Q(B)$ in the order in which they occur on its spine, where $b_k=r(S)$, and let $a_k,a_{k-1},\ldots,a_{m+1}$ be their respective mates. Since $A$ has an isolated vertex, $m<k$. The terminal labels in what follows refer to these new numberings.

For $0\leq i\leq m$, let $I_i$ be the set of leaves $a_p$ with $p>m$ reachable from $a_i$ without passing through $a_{i+1}$ (when $i<m$). For $m+1\leq p\leq k$, let $L_p$ be the set of leaves $b_i$ with $i\leq m$ reachable from $b_p$ without passing through $b_{p-1}$ (when $p>m+1$). The $I_i$ partition the upper leaves outside the spine, and the $L_p$ partition the lower leaves outside the spine. For $1\leq i\leq m<p\leq k$,
\begin{equation}\label{eq:interleave}
a_p\in I_0\cup\cdots\cup I_{i-1}
\quad\Longleftrightarrow\quad b_i\in L_{m+1}\cup\cdots\cup L_p.
\end{equation}
Indeed, $a_p\in I_0\cup\cdots\cup I_{i-1}$ if and only if $a_ia_p\notin E(A)$, and $b_i\in L_{m+1}\cup\cdots\cup L_p$ if and only if $b_ib_p\in E(B)$. Since $A$ and $B$ are complementary under the mate correspondence,~\eqref{eq:interleave} holds.

If $i<j$, $a_p\in I_i$ and $a_q\in I_j$, then~\eqref{eq:interleave} with $a_j$ implies $p>q$. Since the sets $I_i$ partition $\{a_{m+1},\ldots,a_k\}$, every nonempty $I_i$ has the form $\{a_h,a_{h+1},\ldots,a_l\}$. For $0\leq i\leq m$, let $I^{\mathrm{ord}}_i$ be the sequence of vertices in $I_i$ in decreasing index order (the empty sequence if $I_i=\emptyset$). Let $\sigma$ be the sequence obtained by concatenating $I^{\mathrm{ord}}_0,(a_1),I^{\mathrm{ord}}_1,\ldots,(a_m),I^{\mathrm{ord}}_m$.

For $1\leq i\leq m$, the set of leaves preceding $a_i$ in $\sigma$ is $I_0\cup\cdots\cup I_{i-1}$. By~\eqref{eq:interleave}, the last such vertex $a_p$ in $\sigma$ satisfies $b_i\in L_p$ (such a vertex exists since $b_k=r(S)$). Thus, if $a_i,\ldots,a_j$ is a maximal consecutive subsequence of spine terminals in $\sigma$, and $a_p$ immediately precedes $a_i$, then $L_p=\{b_i,\ldots,b_j\}$. Each maximal consecutive subsequence of upper tent leaves in $\sigma$ consists of the vertices of some nonempty $I_h$, and is preceded by $a_h$ if $h>0$. Therefore the bases of the upper and lower tents occur in the orders specified in Definition~\ref{def:framework}, with the apex of each tent after the first equal to the mate of the last terminal of the preceding base. If $m>0$, the parent of $a_1$ is outside $V(A)$ and has outdegree at least two by Definition~\ref{def:basis}(iii), so it has a leaf descendant in $I_0$ by Definition~\ref{def:basis}(i). If $m=0$, then $I_0=V(A)$. In either case $I_0\ne\emptyset$.

The last tent is upper if and only if $I_m\ne\emptyset$; otherwise it is lower. In the former case $a_m$ is not a leaf of $T$ and $b_{m+1}$ is a leaf of $S$; in the latter case $a_m\in L(T)$ and $b_{m+1}\notin L(S)$. Thus the paired leaf sets in Definition~\ref{def:framework} hold (when $m=0$, the upper spine is just $a_0$).

For each nonempty $I_i$, its tent is the union of the directed $a_i$--$t$ paths for $t\in I_i$; similarly, for each nonempty $L_p$ its tent is the union of the directed $b_p$--$t$ paths for $t\in L_p$. These tents are pairwise vertex-disjoint and contain every vertex outside the two spines, since every leaf is a terminal. Let $u,v$ be successive vertices of $a_0,a_1,\ldots,a_m$ or $b_k,b_{k-1},\ldots,b_{m+1}$, and let $w$ be the parent of $v$. If $w\ne u$, then $w$ is not a terminal and has outdegree at least two by Definition~\ref{def:basis}(iii). A branch at $w$ not containing $v$ ends at a leaf in the base of the tent rooted at $u$. Hence $w$ is a nonleaf vertex of this tent. If the base is empty, $w=u$. This verifies the construction in Definition~\ref{def:framework}.

It remains to verify Definition~\ref{def:coherent}(i)--(iii). By Definition~\ref{def:basis}(i) and Lemma~\ref{lem:border}, $G[V(T)\cup V(S)]=D$. The orderings in Lemma~\ref{lem:border}, together with singleton bags for the nonterminals, give Definition~\ref{def:coherent}(i). By Definition~\ref{def:border}(i), $W_s$ is complete to $W_t$ whenever $st\in E(A)\cup E(B)$. If $t$ is a spine terminal that is not a leaf of its basis, then by Definition~\ref{def:basis}(i),(iv), $W_t$ is complete to every other bag whose label is comparable with $t$ in that arborescence. Suppose now that $m\geq1$ and $a_m\in L(T)$; the case $b_{m+1}\in L(S)$ is symmetric. Since $a_m\in Q(A)$ and distinct leaves are nonadjacent, $N_A[a_j]\subseteq N_A[a_m]$ for some $1\leq j<m$. Let $i=\max\{j:1\leq j<m,\ N_A[a_j]\subseteq N_A[a_m]\}$. Let $u$ be the parent of $a_m$ in $T$. If $u\ne a_i$, then $u$ has outdegree at least two: this holds by Definition~\ref{def:basis}(iii) if $u\notin V(A)$, while if $u\in V(A)$ has outdegree one, it is $a_{m-1}$ and $N_A[a_{m-1}]\subseteq N_A[a_m]$, contrary to the choice of $i$. Hence $u$ has a leaf descendant $s\ne a_m$. Then $a_is\in E(A)$ and $a_ms\notin E(A)$, contrary to $N_A[a_i]\subseteq N_A[a_m]$. Thus $u=a_i=a_{m-1}$. Every vertex in $W_{a_m}$ is adjacent to $a_{m-1}$ by Definition~\ref{def:border}(i). By Definition~\ref{def:basis}(v), every vertex of $W_{a_m}$ is complete to all bags on the directed $a_0$--$a_{m-1}$ path. By Definition~\ref{def:basis}(i),(iv),(v), $a_0$ is complete to $W_t$ for every $t\in V(T)\setminus\{a_0\}$. This verifies Definition~\ref{def:coherent}(ii).

Let $t$ be a tent leaf with apex $a$, and let $(J,R)$ be $(J_A,T)$ or $(J_B,S)$ according as $t\in V(T)$ or $t\in V(S)$. Let $P$ be the directed path from $r(R)$ to the parent of $t$, and let $P_a$ be its subpath from $r(R)$ to $a$. By Definition~\ref{def:basis}(v), for every $v\in W_t$ there is an initial subpath $P_v$ of $P$ such that $N_J(v)\setminus W_t=W(V(P_v))$. Since $a=r(R)$ or $a$ is a spine terminal, $V(P_a)\subseteq V(P_v)$. Thus $W_t$ is complete to $V(P_a)$. If $R_t$ denotes the directed $r(R)$--$t$ path, then $N_J(v)\setminus W_t\subseteq W(V(R_t)\setminus\{t\})$ for every $v\in W_t$, so $W_t$ is anticomplete to $W(V(R)\setminus V(R_t))$. Moreover, $N_J(v)\setminus(W_t\cup W(V(P_a)))=V(P_v)\setminus V(P_a)$, an initial segment of the internal vertices of the directed $a$--$t$ path. This verifies Definition~\ref{def:coherent}(iii). By Lemma~\ref{lem:border}, all edges between $J_A$ and $J_B$ lie between matched terminal bags, and the orderings on these bags are common to both borders and the cross-edges. Thus $G$ is a coherent blow-up of a 5-framework.
\end{proof}

\section{The structure theorem and its consequences}\label{sec:structure}
\begin{proof}[Proof of Theorem~\ref{thm:main}]
If $G$ is a blow-up of a 5-cycle or a coherent blow-up of a 5-framework, Lemmas~\ref{lem:cycle} and~\ref{lem:suff} imply that $G$ is 5-holed and centre-free. Conversely, suppose that $G$ is 5-holed and centre-free. If $G$ contains no induced theta, pyramid or prism, Lemma~\ref{lem:cookcycle} implies that it is a blow-up of a 5-cycle. Otherwise, $G$ contains a theta, a pyramid or a prism. Let $d_1,d_2,d_3$ be the lengths of its three paths. Since all three holes have length five, $d_1=d_2=d_3$. For a theta their common length $d$ would satisfy $2d=5$, and for a prism $2d+2=5$, both impossible. Thus the configuration is a pyramid and $2d+1=5$, so $d=2$. This pyramid is a three-bar apexed 5-frame.

Let $F$ be an apexed 5-frame of $G$ with the maximum number of bars, and let $H$ be a maximal induced strong blow-up of $F$. Lemma~\ref{lem:border} gives two borders with common initial-segment orderings on the terminal bags. Lemma~\ref{lem:compose} then shows that $G$ is a coherent blow-up of a 5-framework.
\end{proof}
A graph $G$ is \emph{odd-signable} if there exists a function $f:E(G)\to\{0,1\}$ such that $\sum_{e\in E(C)}f(e)$ is odd for every triangle or hole $C$ of $G$.

\begin{lemma}[{\cite[Theorem 4.2]{silva}}]\label{lem:wheel}
Let $G$ be a connected $C_4$-free odd-signable graph. If $G$ has a hole $C$ and a vertex $v\in V(G)\setminus V(C)$ complete to $V(C)$, then $G$ has a star cutset.
\end{lemma}

We next consider graphs with no star cutset. Every nonempty clique cutset is a star cutset. If a connected graph $G$ containing a hole $C$ has a universal vertex $c$, let $u,v\in V(C)$ with $uv\notin E(G)$. Then $V(G)\setminus\{u,v\}$ is a star cutset centred at $c$. Every 5-holed graph is odd-signable, as witnessed by $f(e)=1$ for every $e\in E(G)$. By Lemma~\ref{lem:wheel}, a connected 5-holed graph with no star cutset is centre-free.

We observe also that if an ordered clique of the whole graph $G$ contains two vertices $u,v$ with $u$ preceding $v$, and each outside vertex is adjacent to an initial segment of that ordering, then $N_G[v]\subseteq N_G[u]$. If $v$ is not universal, $N_G(v)$ is a star cutset centred at $u$: its deletion isolates $v$ from a nonneighbour. Hence if $G$ has a hole and no star cutset, every such ordered clique is a singleton.
\begin{proof}[Proof of Corollary~\ref{cor:star}]
Suppose that $G$ is 5-holed. It has no clique cutset, universal vertex or 5-centre, by the preceding observations. If it is a blow-up of a 5-cycle, all its bags are singletons, and the existence of a hole implies that $G$ is a 5-cycle.

Otherwise, by the proof of Theorem~\ref{thm:main}, $G$ contains an apexed 5-frame $F$ with the maximum number of bars and a maximal induced strong blow-up $H$ of $F$. Assume that the apex is $a_0$. We choose representatives as in Lemma~\ref{lem:order} and put $T_A=W(V(A))$, $T_B=W(V(B))$. By Proposition~\ref{prop:side}, each component $C$ of $G-V(H)$ satisfies $N_H(C)\subseteq W(V(A^+))$ or $N_H(C)\subseteq W(V(B^+))$. Let $K=\{a_0\}\cup T_A\subseteq N_G[a_0]$. If $W_{a_0}\setminus\{a_0\}\ne\emptyset$ or there is a component $C$ of $G-V(H)$ with $N_H(C)\subseteq W(V(A^+))$, then $G-K$ is disconnected, so $K$ is a star cutset. Since $G$ has no star cutset, $W_{a_0}=\{a_0\}$ and $N_H(C)\not\subseteq W(V(A^+))$ for every component $C$ of $G-V(H)$. Let $b$ be the representative of a universal vertex of $B$. Since $T_B\subseteq N_G[b]$, the existence of a component $C$ of $G-V(H)$ with $N_H(C)\subseteq W(V(B^+))$ would make $T_B$ a star cutset. Hence $G=H$. Lemma~\ref{lem:order} and the preceding observation now imply that every bag of $H$ is a singleton. Thus $G=F$.

Conversely, a 5-cycle is 5-holed. In an apexed 5-frame, $A^+$ and $B^+$ are chordal, since they are threshold graphs, and the bars form a matching. Thus every hole contains a positive even number of bars. If it contains at least four bars, the first and third bars in cyclic order have adjacent ends on one side, contrary to the fact that the hole is induced. Thus it contains exactly two bars. By complementarity and $P_4$-freeness, the two induced paths in $A^+$ and $B^+$ joining their ends have lengths one and two. The hole has length five, proving the converse.
\end{proof}

\section{Graphs with 5-centres}\label{sec:centres}
The restriction on 5-centres in Theorem~\ref{thm:main} is necessary. We first describe the effect of adding a vertex to a 5-holed graph.

\begin{defn}\label{def:ear}
Let $H$ be a graph and $S\subseteq V(H)$. An \emph{$S$-ear} is an induced path $P=p_1\cdots p_n$ in $H$ with $n\geq3$, $p_1,p_n\in S$ and $V(P)\setminus\{p_1,p_n\}\subseteq V(H)\setminus S$. We say that $(H,S)$ is \emph{5-admissible} if every $S$-ear has length three. If in addition $S$ contains the vertex set of a 5-hole of $H$, adding a new vertex with neighbourhood $S$ is called an \emph{admissible 5-centre extension}.
\end{defn}

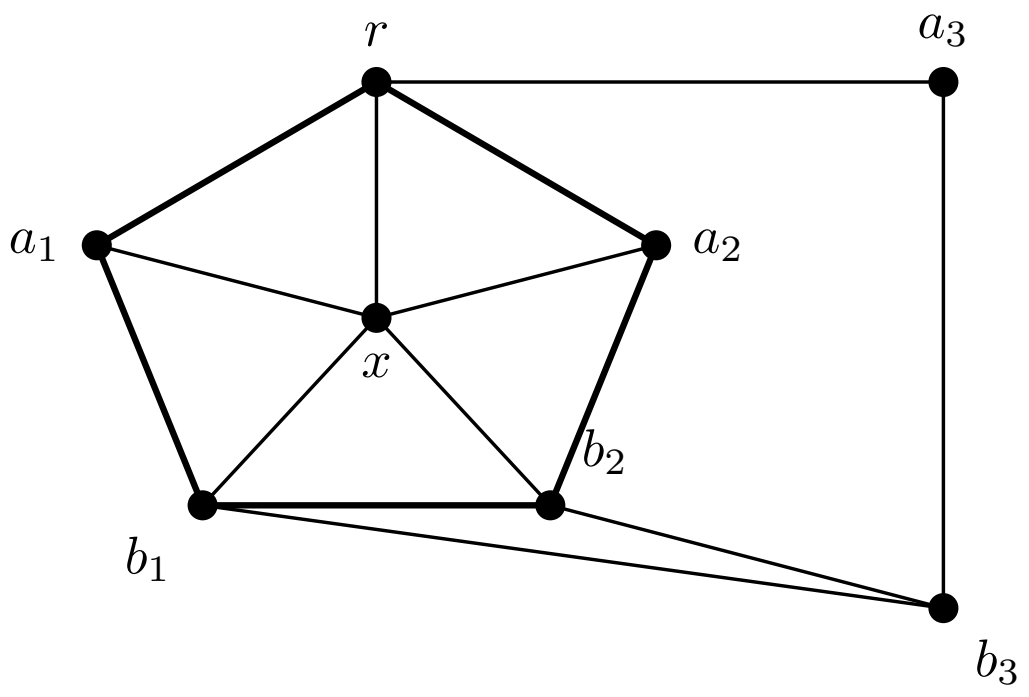
\begin{figure}[!htbp]
\centering
\begin{tikzpicture}[x=1.00cm,y=.80cm,vertex/.style={circle,fill=black,inner sep=2pt},line width=.65pt]
\coordinate (r) at (0,2);
\coordinate (a1) at (-1.85,.65); \coordinate (b1) at (-1.15,-1.5);
\coordinate (b2) at (1.15,-1.5); \coordinate (a2) at (1.85,.65);
\coordinate (x) at (0,.05);
\coordinate (a3) at (3.75,2); \coordinate (b3) at (3.75,-2.35);
\draw[very thick] (r)--(a1)--(b1)--(b2)--(a2)--cycle;
\foreach \v in {r,a1,b1,b2,a2}{\draw (x)--(\v);}
\draw (r)--(a3)--(b3)--(b1);\draw (b3)--(b2);
\node[vertex,label=above:$r$] at (r) {};
\node[vertex,label=left:$a_1$] at (a1) {};
\node[vertex,label=below left:$b_1$] at (b1) {};
\node[vertex,label=above right:$b_2$] at (b2) {};
\node[vertex,label=right:$a_2$] at (a2) {};
\node[vertex,label=above:$a_3$] at (a3) {};
\node[vertex,label=below right:$b_3$] at (b3) {};
\node[vertex,label=below:$x$] at (x) {};
\end{tikzpicture}
\caption{The graph in Example~\ref{ex:obstruction}. The thick edges form the 5-hole $ra_1b_1b_2a_2r$, and $x$ is complete to its vertex set.}
\label{fig:obstruction}
\end{figure}

\begin{lemma}\label{lem:ear}
Let $H$ be 5-holed, and let $G$ be obtained from $H$ by adding a vertex $x$ with neighbourhood $S$. Then $G$ is 5-holed if and only if $(H,S)$ is 5-admissible.
\end{lemma}
\begin{proof}
Since $H$ is 5-holed, every hole of $G$ not containing $x$ has length five. For a cycle $C$ of $G$ of length at least four with $x\in V(C)$, $C$ is a hole if and only if $C-x$ is an $S$-ear of $H$. In this case $|E(C)|=|E(C-x)|+2$. Thus $G$ is 5-holed if and only if $(H,S)$ is 5-admissible.
\end{proof}
\begin{example}\label{ex:obstruction}
There is an 8-vertex 5-holed graph with no clique cutset or universal vertex that is neither a blow-up of a 5-cycle nor a coherent blow-up of a 5-framework.
Let $P$ be the graph with vertices $r,a_1,a_2,a_3,b_1,b_2,b_3$ and edges $ra_i,a_ib_i$ ($1\leq i\leq3$), together with $b_1b_2,b_1b_3,b_2b_3$. This is an apexed 5-frame, hence 5-holed. Let $S=\{r,a_1,b_1,b_2,a_2\}$, the vertex set of a 5-hole. The only $S$-ears in $P$, up to reversal, are $ra_3b_3b_1$ and $ra_3b_3b_2$, since $P-S$ is the edge $a_3b_3$ and neither endpoint of that edge has two nonadjacent neighbours in $S$. Let $G$ be obtained from $P$ by adding a vertex $x$ with $N_G(x)=S$. By Lemma~\ref{lem:ear}, $G$ is 5-holed.

Every vertex of $G$ has a nonneighbour. The maximal cliques of $G$ are $\{r,a_i,x\}$ and $\{a_i,b_i,x\}$ for $i=1,2$, together with $\{b_1,b_2,x\}$, $\{b_1,b_2,b_3\}$, $\{r,a_3\}$ and $\{a_3,b_3\}$. For every maximal clique $K$ listed above, $G-K$ is connected and $N_G(v)\setminus K\ne\emptyset$ for every $v\in K$ (see Figure~\ref{fig:obstruction}). Hence $G-X$ is connected for every clique $X\subseteq K$. Thus $G$ has no clique cutset. Since $x$ is a 5-centre, Lemmas~\ref{lem:cycle} and~\ref{lem:suff} imply that $G$ is neither of the two types of blow-ups.
\end{example}

We now give a recursive description of the 5-holed graphs. Let $G_1,G_2$ be induced subgraphs of a graph $G$ with $G=G_1\cup G_2$ and $V(G_1)\cap V(G_2)$ a clique of $G$. Then $G$ is called a clique-sum of $G_1$ and $G_2$. Let $\mathcal R_5$ be the smallest class containing all chordal graphs, all blow-ups of 5-cycles, and all coherent blow-ups of 5-frameworks, and closed under disjoint union, clique-sums, adding a universal vertex, and admissible 5-centre extensions.
\begin{theorem}\label{thm:recursive}
A graph $G$ is 5-holed if and only if $G\in\mathcal R_5$.
\end{theorem}
\begin{proof}
Chordal graphs are 5-holed by definition, and the two remaining generating classes consist of 5-holed graphs by Lemmas~\ref{lem:cycle} and~\ref{lem:suff}. Disjoint union preserves the property. If $G$ is a clique-sum of $G_1,G_2$ along the clique $K=V(G_1)\cap V(G_2)$, then for every hole $C$ of $G$, $|V(C)\cap K|\leq2$ and $C-K$ is connected. Since $V(G_1)\setminus K$ is anticomplete to $V(G_2)\setminus K$, $C$ is contained in $G_1$ or $G_2$. A universal vertex belongs to no hole, and admissible 5-centre extensions preserve the 5-holed property by Lemma~\ref{lem:ear}. Hence every graph in $\mathcal R_5$ is 5-holed.

For the converse, let $G$ be 5-holed. We proceed by induction on $|V(G)|$. If $G$ is chordal, then $G\in\mathcal R_5$. If $G$ is disconnected, every component of $G$ belongs to $\mathcal R_5$ by induction, so $G\in\mathcal R_5$. If $G$ has a universal vertex $v$, then $G-v\in\mathcal R_5$ by induction, and hence $G\in\mathcal R_5$. If $G$ has a clique cutset $K$, let $C$ be a component of $G-K$. By induction, $G[K\cup V(C)],G-V(C)\in\mathcal R_5$. Their clique-sum is $G$, so $G\in\mathcal R_5$. We may therefore assume $G$ is connected, contains a hole, and has neither a clique cutset nor a universal vertex. If $G$ is centre-free, then by Theorem~\ref{thm:main}, $G$ is a blow-up of a 5-cycle or a coherent blow-up of a 5-framework, so $G\in\mathcal R_5$. Otherwise let $x$ be a 5-centre of $G$. By induction, $H=G-x$ belongs to $\mathcal R_5$. The set $S=N_G(x)$ contains the vertex set of a 5-hole of $H$, and $(H,S)$ is 5-admissible by Lemma~\ref{lem:ear}. Hence $G$ is obtained from $H$ by an admissible 5-centre extension and belongs to $\mathcal R_5$.
\end{proof}
It would be of interest to obtain a non-recursive description of the connected 5-holed graphs with a 5-centre, no clique cutset and no universal vertex.

\section*{Declaration of generative AI and AI-assisted technologies}
During the preparation of this manuscript, the author used ChatGPT for language editing and presentation. The author reviewed and revised the output and takes full responsibility for the content of the article.

\end{document}